\documentclass{article}
\usepackage{graphicx} 

\usepackage{graphicx}          
\usepackage{amsmath,amssymb}   
\usepackage{amsthm}            
\usepackage{booktabs}          
\usepackage{enumitem}          
\usepackage{float}
\usepackage{tikz}

\usepackage{cite}
\usepackage{caption}          
\usepackage{authblk}   

\usetikzlibrary{positioning}
\usetikzlibrary{fit}
\usetikzlibrary{shapes.geometric}

\DeclareMathOperator{\Aut}{Aut}
\DeclareMathOperator{\Sym}{Sym}
\DeclareMathOperator{\Div}{Div}
\DeclareMathOperator{\id}{id}
\newcommand{\J}{\mathcal J}

\newcommand{\card}[1]{\lvert #1\rvert}
\newcommand{\restr}[2]{\left.#1\right|_{#2}}

\newtheoremstyle{myplain}%
  {3pt}
  {3pt}
  {\itshape}
  {}
  {\bfseries}
  {}
  { }
  {\thmname{#1}\thmnumber{ #2}\thmnote{ (#3)}}

\theoremstyle{myplain}
\newtheorem{theorem}{Theorem}[section]
\newtheorem{lemma}[theorem]{Lemma}

\newtheorem{corollary}[theorem]{Corollary}
\newtheorem{example}[theorem]{Example}
\newtheorem{remark}[theorem]{Remark}
\newtheorem{definition}[theorem]{Definition}
\newtheorem{problem}[theorem]{Problem}

\title{\textbf{Automorphism Groups of Divisibility Graphs of Semigroups
}}
\author{Xuan Yang, Yong Shao, Lingli Zeng \\ School of Mathematics, Northwest University, \\ Xi'an, Shaanxi Province, P.R. China}

\date{}

\begin{document}

\maketitle

\begin{abstract}
We determine the full automorphism group of the divisibility graph
$\operatorname{Div}(S)$ of an arbitrary semigroup $S$. 
Let $Q=S/\mathcal{J}$ be the poset of Green's $\mathcal{J}$-classes
ordered by inclusion of principal two-sided ideals, and put
$w(A)=|A|$ for $A\in Q$. 
We prove that the natural action on the $\mathcal{J}$-classes induces a split epimorphism onto the group $\operatorname{Aut}(Q,w)$ of weight-preserving order automorphisms.
Its kernel consists of all independent permutations within the
$\mathcal{J}$-classes. Consequently,
\[
\operatorname{Aut}(\operatorname{Div}(S))
\cong
\left(\prod_{A\in Q}\operatorname{Sym}(A)\right)
\rtimes \operatorname{Aut}(Q,w).
\]
We illustrate this decomposition by computing all sixteen
automorphisms of the divisibility graph of a seven-element Clifford
semigroup.
\end{abstract}


\footnotetext[1]{Yong Shao is the corresponding author (yongshaomath@126.com).}
\footnotetext[2]{\textbf{Funding.} Xuan Yang, Yong Shao, and Lingli Zeng are
supported by Shaanxi provincial Natural Science Basic Research Program
Project (No.~2025JC-YBMS-086).}

\section{Introduction}
The study of graphs associated with groups and semigroups, including Cayley graphs, power graphs, commuting graphs and divisibility graphs, has long attracted considerable attention.
Many researchers have investigated the structures and graph-theoretic properties of these graphs, as well as related combinatorial properties (see~\cite{Kelarev2006,Luo2011,Cheng2024,Cheng2025,
Araujo2015,Paulista2025,Kelarev2002,Quinn2004,Hao2010}). 
Among the various problems concerning these graphs, determining their automorphism groups is an important topic in algebraic graph theory.
In 1976, Imrich and Watkins~\cite{ImrichWatkins1976} investigated the automorphism groups of Cayley graphs of finite groups.
Godsil~\cite{Godsil1981} subsequently investigated under what conditions a given transitive permutation group $G$ can be realized as the full automorphism group of a graph $X$.
For power graphs, Doostabadi et al.~\cite{DoostabadiErfanianJafarzadeh2015} investigated the automorphism groups of power graphs of finite cyclic groups.
In 2016, Feng et al.~\cite{FengMaWang2016} determined the full automorphism groups of both the directed and undirected power graphs of arbitrary finite groups.
This line of research was subsequently extended to main supergraphs
and cyclic graphs by Hamzeh and Ashrafi~\cite{HamzehAshrafi2017},
and to both directed and undirected reduced power graphs by
Anitha and Rajkumar~\cite{AnithaRajkumar2025}.
For certain classes of semigroups, Cheng et al.~\cite{Cheng2025} described the automorphism groups of power graphs of completely regular semigroups and characterized the completely simple semigroups whose automorphism groups
coincide with those of their power graphs.
Yang et al.~\cite{YangChengZengShao2025} obtained a corresponding
characterization for finite completely $0$-simple semigroups.
For zero-divisor graphs, Dol\v{z}an and Verret~\cite{DolzanVerret2024}
determined the automorphism group of the zero-divisor digraph
of the matrix semiring over a commutative antiring with
finitely many zero-divisors.
More recent results on the automorphism groups of Cayley graphs and commuting graphs can be found in~\cite{HuangYang2026,BrydenRowley2026}.

Among the various graphs associated with semigroups, divisibility graphs are closely related to the ideal structure of semigroups and to Green's relations.
For a semigroup $S$, the divisibility graph 
$\Div(S)$ is a directed graph with vertex set $S$ in which,
for any distinct $a,b\in S$, there is an arc from $a$ to $b$ if and only if $a\in S^1bS^1$ (see~\cite{Kelarev2002}).
Kelarev and Quinn~\cite{Kelarev2002} characterized divisibility $D$-saturated commutative semigroups.
Quinn~\cite{Quinn2004} subsequently extended the study of the divisibility $D$-saturated property to monomial matrix semigroups.
Hao and Luo~\cite{Hao2010} described the structures of divisibility graphs of completely regular semigroups and characterized the divisibility $D$-saturated property of such semigroups.
Cheng et al.~\cite{ChengShaoMa2025} investigated graphs associated with Green's relations and characterized the structures of Green's graphs of finite semigroups
using generalized lexicographic products.

In our previous work~\cite{YangShaoZeng2026}, we investigated the structure of divisibility graphs of arbitrary semigroups.
Based on the structural properties established therein, the present paper determines the full automorphism group of the divisibility graph of an arbitrary semigroup
and establishes its semidirect product decomposition.
More precisely, we prove that
$\operatorname{Aut}(\operatorname{Div}(S))
\cong
\left(
\prod_{A\in S/\mathcal{J}}\operatorname{Sym}(A)
\right)
\rtimes
\operatorname{Aut}(S/\mathcal{J},w)$,
where $w(A)=|A|$ for every $A\in S/\mathcal{J}$.
We also interpret this decomposition in terms of a split
short exact sequence by identifying the kernel of the
induced homomorphism and constructing an explicit splitting.

The paper is organized as follows.
Section 2 recalls the necessary preliminaries.
Section 3 describes the automorphism group of the divisibility graph of an arbitrary semigroup, establishes its semidirect product decomposition, and illustrates the main result with an example.

\section{Preliminaries}
Let $S$ be a semigroup. 
We denote by $S^1$ the semigroup $S$ with an identity adjoined if necessary.
For $a,b\in S$, Green's $\J$-relation is defined by
$a\,\J\,b \Longleftrightarrow S^1aS^1=S^1bS^1$.
We denote by $J_a$ the $\J$-class containing $a$, and write $S/\J$ for the set of all $\J$-classes, that is, $S/\J=\{J_a:a\in S\}$.
Define a partial order on $S/\J$ by 
$J_a\le J_b \Longleftrightarrow S^1aS^1\subseteq S^1bS^1$
(see~\cite{Howie1995}, Section~2.1).

The divisibility graph of a semigroup $S$, denoted by $\Div(S)$, is the directed graph with vertex set $S$ in which, for any distinct $a,b\in S$,
$a\longrightarrow b \Longleftrightarrow a\in S^1bS^1$ (see~\cite{Kelarev2002}).
Let $\Gamma=(V,E)$ be a directed graph.
An \emph{automorphism} of $\Gamma$ is a bijection $f:V\to V$
such that
$(x,y)\in E\Longleftrightarrow(f(x),f(y))\in E,
\quad x,y\in V$.
The group of all automorphisms of $\Gamma$ under composition
is denoted by $\Aut(\Gamma)$ (see~\cite{Bondy2008}).
Let $(P,\le_P)$ and $(Q,\le_Q)$ be two posets.
A bijection $\varphi:P\to Q$ is called an \emph{order isomorphism}
if 
$x\le_P y\Longleftrightarrow\varphi(x)\le_Q\varphi(y),
\quad x,y\in P$.
An order isomorphism from a poset onto itself is called
an \emph{order automorphism}.
We denote by $\Aut(P)$ the order automorphism group of $(P,\le_P)$ (see~\cite{DaveyPriestley2002}).

\begin{definition}
\textup{\cite{Oman}}
Let $(P,\le)$ be a poset, and let $w$ be a function on $P$ taking nonzero cardinal values. 
The triple $(P,\le,w)$ is called a \emph{weighted poset}, and $w(x)$ is called the weight of $x$.
\end{definition}

\begin{definition}
Let $(P,\le_P,w_1)$ and $(Q,\le_Q,w_2)$ be two weighted posets.
An order isomorphism $\varphi:P\to Q$ is called an
\emph{isomorphism of weighted posets} if
$w_2(\varphi(x))=w_1(x)$ for all $x\in P$.
An isomorphism from a weighted poset $(P,\le,w)$ onto itself
is called an \emph{automorphism} of $(P,\le,w)$.
We denote by $\Aut(P,w)$ the automorphism group of $(P,\le,w)$,
that is,
\[
\Aut(P,w)=
\{\sigma\in\Aut(P):w(\sigma(x))=w(x),\ \forall x\in P\}.
\]
Clearly, $\Aut(P,w)$ is a subgroup of $\Aut(P)$.
\end{definition}

Throughout the paper, $\Sym(X)$ denotes the full symmetric group on a set $X$. 
The composition of mappings is performed from right to left, that is, $fg=f\circ g$.
For a mapping $f:S\to S$ and a subset $A\subseteq S$,
we write $f(A)=\{f(a):a\in A\}$.

\section{The automorphism group of a divisibility graph}
Throughout this section, let $S$ be an arbitrary semigroup, let $Q=S/\mathcal{J}$, and define $w(A)=|A|$ for every $A\in Q$.

In our previous work~\cite[Theorem 3.5]{YangShaoZeng2026}, we established the structural description of the divisibility graph of an arbitrary semigroup in terms of its weighted quotient poset of $\J$-classes.
For our present investigation, we recall the following structural properties from~\cite[Lemma 3.1, Propositions 3.2 and 3.6(i)]{YangShaoZeng2026}.

\begin{lemma}
\textup{\cite{YangShaoZeng2026}}
\label{lemma: J-structure}
Let $S$ be a semigroup and $a,b\in S$ with $a\ne b$.
The following statements hold.
\begin{enumerate}[label=(\roman*)]
 \item The following are equivalent:
 \[
 a\longrightarrow b\text{ in }\operatorname{Div}(S),\qquad
 S^1aS^1\subseteq S^1bS^1,\qquad
 J_a\le J_b.
 \]

 \item If $J_a=J_b$, then both $a\longrightarrow b$ and
 $b\longrightarrow a$ occur. 
 If $J_a<J_b$, then every element of $J_a$ has a directed edge to every element of $J_b$, and no edge points in the opposite direction. 
 If $J_a$ and $J_b$ are incomparable, then there is no edge between these two classes.

 \item The strongly connected components of $\operatorname{Div}(S)$ are precisely
 the $\mathcal{J}$-classes of $S$.
\end{enumerate}
\end{lemma}

We first consider the automorphisms of $\Div(S)$ that fix each $\J$-class of $S$ setwise.

\begin{lemma}
\label{lemma: N}
Let 
\[
 N=\{f\in \operatorname{Aut}(\operatorname{Div}(S)):f(A)=A,  \forall A\in Q\}.
\]
Then $N\trianglelefteq \operatorname{Aut}(\operatorname{Div}(S))$, and 
\[
 N\cong\prod_{A\in Q}\operatorname{Sym}(A).
\]
\end{lemma}

\begin{proof}
(i) We show that $N$ is a normal subgroup of $\operatorname{Aut}(\operatorname{Div}(S))$.

Clearly, $\operatorname{id}_S\in N$.
If $g,h\in N$, then for every $A\in Q$,
\[
(gh)(A)=g(h(A))=g(A)=A.
\]
Thus $gh\in N$.

Moreover, if $g\in N$, then $g(A)=A$ for every $A\in Q$.
Then we have $g^{-1}(g(A))=g^{-1}(A)$, i.e., $g^{-1}(A)=A$ for every $A\in Q$.
Hence $g^{-1}\in N$.

Therefore, $N$ is a subgroup of $\operatorname{Aut}(\operatorname{Div}(S))$.

Next, we show that
$N\trianglelefteq\operatorname{Aut}(\operatorname{Div}(S))$.

Let $f\in\operatorname{Aut}(\operatorname{Div}(S))$
and $g\in N$.
For every $A\in Q$, since $f$ is a graph automorphism,
it maps strongly connected components to strongly
connected components. 
By Lemma~\ref{lemma: J-structure}(iii), the strongly connected components of
$\operatorname{Div}(S)$ are precisely the
$\mathcal{J}$-classes of $S$.
Thus, there exists $B\in Q$ such that $f(B)=A$, i.e., $f^{-1}(A)=B$.
Since $g\in N$, we have $g(B)=B$.
Consequently,
\[
(fgf^{-1})(A)=f(g(f^{-1}(A)))=f(g(B))=f(B)=A.
\]
Thus $fgf^{-1}\in N$.
Thus, $N\trianglelefteq\operatorname{Aut}(\operatorname{Div}(S))$.  

(ii) We show that $N\cong\prod_{A\in Q}\operatorname{Sym}(A)$.
Define
\[
 \Phi:N\longrightarrow\prod_{A\in Q}\operatorname{Sym}(A),\qquad
 \Phi(f)=(\restr{f}{A})_{A\in Q}.
\]
For any $f\in N$, $f(A)=A$ implies that $\restr{f}{A}\in\operatorname{Sym}(A)$, so $\Phi$ is well-defined. 
If $f,g\in N$, then $g(A)=A$, and therefore
\[
 \restr{(fg)}{A}=\restr{f}{A}\circ\restr{g}{A}.
\]
It follows that
\[
 \Phi(fg)=(\restr{(fg)}{A})_{A\in Q}=(\restr{f}{A})_{A\in Q}(\restr{g}{A})_{A\in Q}=\Phi(f)\Phi(g).
\]

If $\Phi(f)=\Phi(g)$, then $\restr{f}{A}=\restr{g}{A}$ for every $A\in Q$. 
Since the $\mathcal{J}$-classes form a partition of $S$, equality of the restrictions implies $f=g$.
Hence $\Phi$ is injective.

To prove surjectivity, take an arbitrary element $p=(p_A)_{A\in Q}\in\prod_{A\in Q}\operatorname{Sym}(A)$ and define $f:S\to S$ by
\[
 f(x)=p_A(x),\qquad x\in A,\ A\in Q.
\]
Since the $\mathcal{J}$-classes form a partition of $S$ and each $p_A$ is a bijection on $A$, the map $f$ is a bijection on $S$ and satisfies $f(A)=A, \restr{f}{A}=p_A$ for every $A\in Q$. 
Moreover, for any distinct $a,b\in S$, we have $J_{f(a)}=J_a$ and $J_{f(b)}=J_b$. By Lemma~\ref{lemma: J-structure}(i),
\[
 a\longrightarrow b\quad\Longleftrightarrow\quad J_a\leq J_b
 \quad\Longleftrightarrow\quad f(a)\longrightarrow f(b).
\]
Thus $f\in \operatorname{Aut}(\operatorname{Div}(S))$, and hence $f\in N$. By construction, $\Phi(f)=(\restr{f}{A})_{A\in Q}=(p_A)_{A\in Q}$. 
Therefore, $\Phi$ is surjective.
Thus, $N\cong\prod_{A\in Q}\operatorname{Sym}(A)$.
\end{proof}

Having determined the structure of $N$, we next show how an automorphism of the weighted poset $(Q,\le,w)$ can be lifted to an automorphism of $\Div(S)$.

Let $w(Q)=\{w(A): A\in Q\}$. 
We use a common labelling for all $\mathcal{J}$-classes having the same cardinality. 
For each $w(A)\in w(Q)$, fix a set $X_{w(A)}$ of cardinality $w(A)$. 
In particular, the same labelling set is used for all classes having the same weight, i.e., if $w(A)=w(B)$, then $X_{w(A)}=X_{w(B)}$.
For every $A\in Q$, fix a bijection
\begin{equation}\label{eq:label}
 e_A:X_{w(A)}\longrightarrow A.
\end{equation}
If $S$ is infinite, these choices are made under the usual axiom-of-choice assumptions. 
Thus, every $a\in S$ has a unique representation $a=e_A(t)$, where $A=J_a$ and $t\in X_{w(A)}$.

\begin{lemma}
\label{lemma: h}
For every $\sigma\in\Aut(Q,w)$, define a map $h_\sigma:S\to S$ by
\begin{equation}\label{eq:lift}
 h_\sigma(e_A(t))=e_{\sigma(A)}(t),\qquad
 A\in Q,\ t\in X_{w(A)}.
\end{equation}
Then $h_\sigma\in\operatorname{Aut}(\operatorname{Div}(S))$ and $h_\sigma(A)=\sigma(A)$ for every $A\in Q$. 
\end{lemma}

\begin{proof}
Since the $\J$-classes form a partition of $S$ and each $e_A:X_{w(A)}\to A$ is a bijection, for each $x\in S$, there exist a unique $A\in Q$ and a unique
$t\in X_{w(A)}$ such that $x=e_A(t)$.
Thus the domain of $h_\sigma$ is precisely $S$.

Since $\sigma$ preserves weights, $w(\sigma(A))=w(A)$, and hence
$X_{w(\sigma(A))}=X_{w(A)}$.
Therefore, for every $t\in X_{w(A)}$, the element
$e_{\sigma(A)}(t)$ in~\eqref{eq:lift} is defined and belongs to
$\sigma(A)\subseteq S$.
Thus $h_\sigma$ is well-defined.

For each $A\in Q$, the restriction
\[
 \restr{h_\sigma}{A}=e_{\sigma(A)}\circ e_A^{-1}
\]
is a bijection from $A$ to $\sigma(A)$. Since $\sigma$ is bijective on $Q$, it follows that $h_\sigma$ is a bijection on $S$ and that $h_\sigma(A)=\sigma(A)$.

Let $x=e_A(t)$ and $y=e_B(u)$ be two distinct elements of $S$, where $A,B\in Q$, $t\in X_{w(A)}$ and $u\in X_{w(B)}$.
We consider the following two cases.

\medskip
\noindent\textbf{Case 1.} $A=B$.
Since $h_\sigma$ is bijective, we have  $x\ne y
\Longleftrightarrow h_\sigma(x)\ne h_\sigma(y)$.
Since $h_\sigma(x)$ and $h_\sigma(y)$ are two distinct elements
of the same $\mathcal J$-class $\sigma(A)$,
by Lemma~\ref{lemma: J-structure}(ii),
we have $x\longrightarrow y
\Longleftrightarrow
h_\sigma(x)\longrightarrow h_\sigma(y)$.

\medskip
\noindent\textbf{Case 2.} $A\ne B$.
Since $\sigma$ is an automorphism of the weighted poset
$(Q,\leq,w)$, by Lemma~\ref{lemma: J-structure}(i), we have
\begin{align*}
x\longrightarrow y\Longleftrightarrow A\leq B\Longleftrightarrow \sigma(A)\leq\sigma(B)\Longleftrightarrow
h_\sigma(x)\longrightarrow h_\sigma(y).
\end{align*}

Therefore $h_\sigma\in \operatorname{Aut}(\operatorname{Div}(S))$.    
\end{proof}

\begin{lemma}
\label{lemma: H}
Let
\[
H=\{h_\sigma:\sigma\in\Aut(Q,w)\}.
\]
Then $H\le \operatorname{Aut}(\operatorname{Div}(S))$, and
\[
H\cong\Aut(Q,w).
\]
\end{lemma}

\begin{proof}
By Lemma~\ref{lemma: h}, we have
$H\subseteq\operatorname{Aut}(\operatorname{Div}(S))$.

First, we show that $h_\sigma h_\tau=h_{\sigma\tau}$
for any $\sigma,\tau\in\Aut(Q,w)$.
For every $x=e_A(t)\in S$, where $A\in Q$ and
$t\in X_{w(A)}$, we have
\begin{align*}
(h_\sigma h_\tau)(x)
&=(h_\sigma h_\tau)(e_A(t)) =h_\sigma (h_\tau (e_A(t)))=h_\sigma(e_{\tau(A)}(t))\\
&=e_{\sigma(\tau(A))}(t)=e_{(\sigma\tau)(A)}(t)=h_{\sigma\tau}(e_A(t))=h_{\sigma\tau}(x).
\end{align*}
Hence $h_\sigma h_\tau=h_{\sigma\tau}$.

Next, we show that $H$ is a subgroup of
$\operatorname{Aut}(\operatorname{Div}(S))$.
For every $A\in Q$ and $t\in X_{w(A)}$, we have
\[
h_{\operatorname{id}_Q}(e_A(t))
=e_{\operatorname{id}_Q(A)}(t)
=e_A(t).
\]
Thus $h_{\operatorname{id}_Q}=\operatorname{id}_S\in H$.

For any $h_\sigma,h_\tau\in H$, since
$\sigma\tau\in\Aut(Q,w)$, we have
\[
h_\sigma h_\tau=h_{\sigma\tau}\in H.
\]

Moreover, for any $h_\sigma\in H$, since
$\sigma^{-1}\in\Aut(Q,w)$, we have
\[
h_\sigma h_{\sigma^{-1}}
=h_{\sigma\sigma^{-1}}
=h_{\operatorname{id}_Q}
=\operatorname{id}_S
\]
and
\[
h_{\sigma^{-1}} h_\sigma
=h_{\sigma^{-1}\sigma}
=h_{\operatorname{id}_Q}
=\operatorname{id}_S.
\]
Thus
\[
h_\sigma^{-1}=h_{\sigma^{-1}}\in H.
\]
Therefore, $H\leq\operatorname{Aut}(\operatorname{Div}(S))$.

Finally, we show that $H\cong\Aut(Q,w)$.
Define a map
\[
\Psi:\Aut(Q,w)\longrightarrow H,\qquad
\Psi(\sigma)=h_\sigma.
\]
By the definition of $H$, the map $\Psi$ is well-defined.

For any $\sigma,\tau\in\Aut(Q,w)$, we have
\[
\Psi(\sigma\tau)
=h_{\sigma\tau}
=h_\sigma h_\tau
=\Psi(\sigma)\Psi(\tau).
\]
Hence $\Psi$ is a group homomorphism.

Suppose that $\Psi(\sigma)=\Psi(\tau)$.
Then $h_\sigma=h_\tau$, and hence, for every $A\in Q$,
\[
h_\sigma(A)=h_\tau(A).
\]
By Lemma~\ref{lemma: h}, we have
\[
\sigma(A)=h_\sigma(A)=h_\tau(A)=\tau(A).
\]
Therefore, $\sigma=\tau$.
Thus $\Psi$ is injective.

By the definition of $H$, the map $\Psi$ is clearly surjective.

Consequently, $\Psi$ is a group isomorphism, and therefore
$H\cong\Aut(Q,w)$.
   
\end{proof}

We next describe the action of a digraph automorphism on the set of $\mathcal{J}$-classes.

\begin{lemma}
\label{lemma: f induced}
Every $f\in \operatorname{Aut}(\operatorname{Div}(S))$ induces an automorphism of the weighted poset $(Q,\leq,w)$ given by
\[
 \sigma_f:Q\longrightarrow Q,\qquad \sigma_f(A)=f(A).
\]
\end{lemma}

\begin{proof}
By Lemma~\ref{lemma: J-structure}(iii), the strongly connected components of $\Div(S)$ are precisely the $\J$-classes of $S$. 
Since a graph automorphism maps strongly connected components to strongly connected components, for every $A\in Q$ there exists a unique $B\in Q$ such that $f(A)=B$. Thus $\sigma_f$ is well-defined. 

Let $A,B\in Q$ and suppose that $\sigma_f(A)=\sigma_f(B)$.
Then $f(A)=f(B)$. Since $f$ is bijective, we have $A=B$.
Thus $\sigma_f$ is injective.

Let $B\in Q$.
Then there exists a unique $A\in Q$ such that $f(A)=B$.
It follows that $\sigma_f(A)=f(A)=B$.
Thus $\sigma_f$ is surjective, and hence bijective.

We next show that $\sigma_f$ preserves the order.
Let $A,B\in Q$. If $A=B$, the assertion is immediate.
If $A\neq B$, choose arbitrary $a\in A$ and $b\in B$.
Since $f$ is a graph automorphism, by 
Lemma~\ref{lemma: J-structure}(i), we have
\begin{align*}
 A\leq B
 \Longleftrightarrow a\longrightarrow b
 \Longleftrightarrow f(a)\longrightarrow f(b)
 \Longleftrightarrow \sigma_f(A)\leq\sigma_f(B).
\end{align*}

Therefore, $A\leq B\Longleftrightarrow\sigma_f(A)\leq\sigma_f(B)$.

Furthermore, the restriction $\restr{f}{A}:A\to f(A)$ is a bijection, and hence
\[
 w(\sigma_f(A))=w(f(A))=\card{f(A)}=\card{A}=w(A).
\]
Therefore $\sigma_f\in\Aut(Q,w)$.
\end{proof}

We are now in a position to establish the main result of this paper.

 \begin{theorem}
 \label{theorem: main}
Let $S$ be an arbitrary semigroup, let $Q=S/\J$, and let $w(A)=\card{A}$ for every $A\in Q$. Then
\begin{equation}\label{eq:main}
 \operatorname{Aut}(\operatorname{Div}(S))\cong
 \left(\prod_{A\in Q}\Sym(A)\right)
 \rtimes \Aut(Q,w).
\end{equation}
\end{theorem}

\begin{proof}
Let $N$ and $H$ be the subgroups constructed in Lemmas~\ref{lemma: N} and~\ref{lemma: H}, respectively. 
Those lemmas give
\begin{align*}
 N&\trianglelefteq\operatorname{Aut}(\operatorname{Div}(S)),\qquad N\cong\prod_{A\in Q}\Sym(A),\\
 H&\le\operatorname{Aut}(\operatorname{Div}(S)),\qquad H\cong\Aut(Q,w).
\end{align*}

It remains to show that $N\cap H=\{\id_S\}$ and $NH=\operatorname{Aut}(\operatorname{Div}(S))$.

First, let $f\in N\cap H$. 
Since $f\in N$, we have $f(A)=A$ for every $A\in Q$.
Since $f\in H$, there exists $\sigma\in\Aut(Q,w)$
such that $f=h_\sigma$. 
Thus, for every $A\in Q$,
\[
 \sigma(A)=h_\sigma(A)=f(A)=A.
\]
Hence $\sigma=\id_Q$, and consequently
$f=h_\sigma=h_{\id_Q}=\id_S$.
Therefore, $N\cap H=\{\id_S\}$.

Next, since $N,H\le \operatorname{Aut}(\operatorname{Div}(S))$, we have $NH\subseteq\operatorname{Aut}(\operatorname{Div}(S))$.
Let $f\in \operatorname{Aut}(\operatorname{Div}(S))$.
By Lemma~\ref{lemma: f induced}, 
$f$ induces an automorphism $\sigma_f\in\Aut(Q,w)$
such that $\sigma_f(A)=f(A)$ for every $A\in Q$.
By the construction of $H$, we have $h_{\sigma_f}\in H$
and
\[
 h_{\sigma_f}(A)=\sigma_f(A)=f(A),
 \qquad A\in Q.
\]

Let $g=fh_{\sigma_f}^{-1}\in \operatorname{Aut}(\operatorname{Div}(S))$.
Then for every $A\in Q$,
\begin{align*}
 g(A)
 &=(fh_{\sigma_f}^{-1})(A)\\
 &=f(h_{\sigma_f}^{-1}(A))\\
 &=f(\sigma_f^{-1}(A))\\
 &=f(f^{-1}(A))\\
 &=A.
\end{align*}
Thus $g\in N$, and hence
$f=gh_{\sigma_f}\in NH$.
Therefore, $\operatorname{Aut}(\operatorname{Div}(S))\subseteq NH$, and consequently $NH=\operatorname{Aut}(\operatorname{Div}(S))$.

Hence,
$\operatorname{Aut}(\operatorname{Div}(S))=N\rtimes H
 \cong
 \left(\prod_{A\in Q}\Sym(A)\right)
 \rtimes\Aut(Q,w).$

\end{proof}

\begin{remark}
The above results can also be interpreted in terms of a split epimorphism. 
The natural action of $\Aut(\Div(S))$ on the set of $\J$-classes induces a group homomorphism
\[
\pi:\Aut(\Div(S))\longrightarrow\Aut(Q,w),
\qquad f\longmapsto\sigma_f,
\]
where $\sigma_f(A)=f(A)$ for every $A\in Q$.
Moreover,
\[
\ker\pi=N\cong\prod_{A\in Q}\Sym(A).
\]

By the construction of $H$, the map
\[
\Psi:\Aut(Q,w)\longrightarrow\Aut(\Div(S)),
\qquad \sigma\longmapsto h_\sigma,
\]
is an injective group homomorphism.
Since $h_\sigma(A)=\sigma(A)$ for every $A\in Q$,
we have
\[
(\pi\circ\Psi)(\sigma)=\pi(h_\sigma)=\sigma,
\]
and hence $\pi\circ\Psi=\id_{\Aut(Q,w)}$.
Thus $\pi$ is a split epimorphism with kernel $N$,
and we obtain the split short exact sequence
\[
1\longrightarrow N
\xrightarrow{\iota}\Aut(\Div(S))
\xrightarrow{\pi}\Aut(Q,w)
\longrightarrow 1,
\]
where $\iota$ is the inclusion homomorphism.
\end{remark}

Theorem~\ref{theorem: main} has three immediate consequences.

\begin{corollary}
Let $S$ be a semigroup. Then the following statements hold.
\begin{enumerate}[label=(\roman*)]
    \item If $S$ is finite, then
    $|\Aut(\Div(S))|
    =
    |\Aut(S/\J,w)|
    \prod\limits_{A\in S/\J}|A|!$.

    \item If $S$ is simple, then $\Aut(\Div(S))\cong\Sym(S)$.
    \item If $S$ is $\J$-trivial, then $\Aut(\Div(S))\cong\Aut(S/\J)$.
\end{enumerate}
\end{corollary}

\begin{remark}
Every $f\in\operatorname{Aut}(\operatorname{Div}(S))$ has a unique expression
$f=gh_{\sigma_f}$, where $g\in N$ and $\sigma_f\in\Aut(Q,w)$.
Although
\[
 f(A)=\sigma_f(A)=h_{\sigma_f}(A),
 \qquad A\in Q,
\]
it does not follow that $f(a)=h_{\sigma_f}(a)$
for every $a\in S$.
In other words, for each $\J$-class $A$, the image sets
$f(A)$ and $h_{\sigma_f}(A)$ are equal, but the restrictions
of $f$ and $h_{\sigma_f}$ to $A$ need not be equal.
\end{remark}

\begin{example}
\label{example: clifford}
Let $S=\{0,a,b,c,d,e,f\}$ be the Clifford semigroup
with identity element $e$ whose Cayley table is shown
in Table~\ref{tab:clifford cayley table}.

\begin{figure}[htbp]
\centering

\begin{minipage}[c]{0.56\textwidth}
\centering
\captionsetup{skip=4pt}
\captionof{table}{Cayley table of the semigroup $S$}
\label{tab:clifford cayley table}

\renewcommand{\arraystretch}{0.9}
\setlength{\arraycolsep}{4pt}
\[
\begin{array}{c|ccccccc}
\cdot & 0 & a & b & c & d & e & f \\ \hline
0     & 0 & 0 & 0 & 0 & 0 & 0 & 0 \\
a     & 0 & a & b & 0 & 0 & a & b \\
b     & 0 & b & a & 0 & 0 & b & a \\
c     & 0 & 0 & 0 & c & d & c & d \\
d     & 0 & 0 & 0 & d & c & d & c \\
e     & 0 & a & b & c & d & e & f \\
f     & 0 & b & a & d & c & f & e
\end{array}
\]
\end{minipage}
\hfill
\begin{minipage}[c]{0.40\textwidth}
\centering

\begin{tikzpicture}[
    class/.style={
        circle,
        draw,
        minimum size=0.8cm,
        inner sep=1pt
    }
]

\node[class] (J0) at (0,0) {$J_0$};
\node[class] (Ja) at (-1.3,1.3) {$J_a$};
\node[class] (Jc) at (1.3,1.3) {$J_c$};
\node[class] (Je) at (0,2.6) {$J_e$};

\draw (J0) -- (Ja);
\draw (J0) -- (Jc);
\draw (Ja) -- (Je);
\draw (Jc) -- (Je);

\end{tikzpicture}

\captionsetup{skip=4pt}
\captionof{figure}{Hasse diagram of $S/\mathcal{J}$}
\label{fig:diamond-hasse}

\end{minipage}
\end{figure}

Since $S0S=\{0\},SaS=SbS=\{0,a,b\}$,
and $ScS=SdS=\{0,c,d\}, SeS=SfS=S$,
the semigroup $S$ has exactly four $\mathcal{J}$-classes:
$J_0=\{0\}, J_a=\{a,b\}, J_c=\{c,d\}, J_e=\{e,f\}$.
The quotient poset $Q=S/\mathcal{J}$ is a four-element
diamond-shaped lattice with $J_0<J_a<J_e, J_0<J_c<J_e$,
where $J_a$ and $J_c$ are incomparable.
The Hasse diagram of $Q$ is shown in Figure~\ref{fig:diamond-hasse}.
Moreover, $w(J_0)=1, w(J_a)=w(J_c)=w(J_e)=2$.

Since every order automorphism of $Q$ fixes both its
least element $J_0$ and its greatest element $J_e$,
and since $J_a$ and $J_c$ have the same weight, we have
$\Aut(Q,w)=\{\id_Q,\sigma\}$,
where
\[
 \sigma=
 \begin{pmatrix}
 J_0&J_a&J_c&J_e\\
 J_0&J_c&J_a&J_e
 \end{pmatrix}.
\]
Thus $\Aut(Q,w)\cong C_2$.

Furthermore, we have
\begin{align*}
 \Sym(J_0)&=\{\id_{J_0}\},\quad
 \Sym(J_a)=\{\id_{J_a},(a\ b)\},\\
 \Sym(J_c)&=\{\id_{J_c},(c\ d)\},\quad
 \Sym(J_e)=\{\id_{J_e},(e\ f)\}.
\end{align*}
Hence $\Sym(J_0)$ is the trivial group and
$\Sym(J_a)\cong\Sym(J_c)\cong\Sym(J_e)\cong C_2$.

Consequently,
\[
 \prod_{A\in Q}\Sym(A)
 =\Sym(J_0)\times\Sym(J_a)\times\Sym(J_c)\times\Sym(J_e)
 \cong C_2\times C_2\times C_2.
\]

By Theorem~\ref{theorem: main}, we obtain
\begin{align*}
 \Aut(\Div(S))
 &\cong
 \left(\prod_{A\in Q}\Sym(A)\right)
 \rtimes\Aut(Q,w)
 \cong
 (C_2\times C_2\times C_2)\rtimes C_2.
\end{align*}
In particular, $\card{\operatorname{Aut}(\operatorname{Div}(S))}=16$.

Let $g_1,g_2,g_3\in\Sym(S)$ be the permutations given by
\[
 g_1=(a\ b),\quad g_2=(c\ d),\quad g_3=(e\ f),
\]
where all unlisted elements of $S$ are fixed.
Clearly, $g_1,g_2,g_3\in N$, and
\[
 N=\langle g_1,g_2,g_3\rangle.
\]

Then
\begin{align*}
 N&=\langle g_1,g_2,g_3\rangle\\
  &=\{\id_S,g_1,g_2,g_3,g_1g_2,g_1g_3,g_2g_3,g_1g_2g_3\}\\
  &=\{g_1^ig_2^jg_3^k:i,j,k\in\{0,1\}\}\\
  &\cong C_2\times C_2\times C_2.
\end{align*}

Choose $X_1=\{1\}$ and $X_2=\{1,2\}$, and fix the
labelling bijections given by
\begin{align*}
 e_{J_0}(1)&=0\\
 e_{J_a}(1)&=a,\qquad e_{J_a}(2)=b,\\
 e_{J_c}(1)&=c,\qquad e_{J_c}(2)=d,\\
 e_{J_e}(1)&=e,\qquad e_{J_e}(2)=f.
\end{align*}

Since $\sigma$ interchanges $J_a$ and $J_c$ and fixes
$J_0$ and $J_e$, by the definition of $h_\sigma$,
we have
\begin{align*}
 h_\sigma(a)&=c,\quad
 h_\sigma(b)=d,\quad
 h_\sigma(c)=a,\quad
 h_\sigma(d)=b,
\end{align*}
and all other elements of $S$ are fixed by $h_\sigma$.

Thus $h_\sigma=(a\ c)(b\ d)$.

Let $t=h_\sigma=(a\ c)(b\ d)$.
Hence $H=\langle t\rangle\cong C_2$.

Consequently, every element of $\Aut(\Div(S))$
can be uniquely expressed as $g_1^ig_2^jg_3^kt^\ell$,
where $i,j,k,\ell\in\{0,1\}$. That is,
\[
 \Aut(\Div(S))
 =\{g_1^ig_2^jg_3^kt^\ell:
 i,j,k,\ell\in\{0,1\}\}.
\]

Explicitly, the sixteen elements are
\[
\begin{array}{c|l@{\qquad}c|l}
 \id_S & \id_S
 & t & (a\ c)(b\ d)\\
 g_1 & (a\ b)
 & g_1t & (a\ c\ b\ d)\\
 g_2 & (c\ d)
 & g_2t & (a\ d\ b\ c)\\
 g_3 & (e\ f)
 & g_3t & (a\ c)(b\ d)(e\ f)\\
 g_1g_2 & (a\ b)(c\ d)
 & g_1g_2t & (a\ d)(b\ c)\\
 g_1g_3 & (a\ b)(e\ f)
 & g_1g_3t & (a\ c\ b\ d)(e\ f)\\
 g_2g_3 & (c\ d)(e\ f)
 & g_2g_3t & (a\ d\ b\ c)(e\ f)\\
 g_1g_2g_3 & (a\ b)(c\ d)(e\ f)
 & g_1g_2g_3t & (a\ d)(b\ c)(e\ f)
\end{array}
\]

Finally, to illustrate the distinction between
a graph automorphism $\varphi$ and its corresponding
lift $h_{\sigma_\varphi}$, consider
\[
 \varphi=g_2t=(a\ d\ b\ c)\in\Aut(\Div(S)).
\]
The automorphism of $(Q,w)$ induced by $\varphi$ is
\[
 \sigma_\varphi=
 \begin{pmatrix}
 J_0&J_a&J_c&J_e\\
 J_0&J_c&J_a&J_e
 \end{pmatrix}
 =\sigma.
\]
By the chosen labelling bijections, we have
\[
 h_{\sigma_\varphi}=h_\sigma=t=(a\ c)(b\ d).
\]

Although
\[
 \varphi(A)=h_{\sigma_\varphi}(A),
 \qquad A\in Q,
\]
we have
\[
 \varphi(a)=d\neq c=h_{\sigma_\varphi}(a).
\]
Thus the image sets of each $\mathcal{J}$-class under $\varphi$
and $h_{\sigma_\varphi}$ are equal, but
$\varphi\neq h_{\sigma_\varphi}$.

\end{example}

For any semigroup $S$, we have $\Aut(S)\leq\Aut(\Div(S))$.
For the semigroup $S$ in Example~\ref{example: clifford}, 
since every automorphism of $S$ fixes the zero element $0$
and the identity element $e$, and preserves both idempotents
and Green's $\J$-relation,
it is easy to verify
that $\id_S$ and $(a\,c)(b\,d)$ are the only two automorphisms of $S$.
Hence,
$\Aut(S)=\{\id_S,(a\,c)(b\,d)\}
\lneq\Aut(\Div(S))$.

The above observation naturally leads to the following problem.

\begin{problem}
Under what conditions on a semigroup $S$ does the equality
$\Aut(S)=\Aut(\Div(S))$ hold?
\end{problem}


\begin{thebibliography}{99}
\bibitem{Kelarev2006}
Kelarev, A. V.
\textit{On Cayley graphs of inverse semigroups}.
Semigroup Forum, 72 (2006), 411--418.

\bibitem{Luo2011}
Luo, Y.; Hao, Y.; Clarke, G. T.
\textit{On the Cayley graphs of completely simple semigroups}.
Semigroup Forum, 82 (2011), 288--295.

\bibitem{Cheng2024}
Cheng, Y.; Shao, Y.; Zeng, L.
\textit{Power graphs of a class of completely 0-simple semigroups}.
Journal of Algebraic Combinatorics, 59 (2024), 697--710.

\bibitem{Cheng2025}
Cheng, Y.; Shao, Y.; Zeng, L.
\textit{Power graphs of completely regular semigroups}.
Semigroup Forum, 111 (2025), 590--602.

\bibitem{Araujo2015}
Araújo, J.; Bentz, W.; Konieczny, J.
\textit{The commuting graph of the symmetric inverse semigroup}.
Israel Journal of Mathematics, 207 (2015), 103--149.

\bibitem{Paulista2025}
Paulista, T.
\textit{Commuting graphs of completely simple semigroups}.
Communications in Algebra, 53 (2025), 4215--4226.

\bibitem{Kelarev2002}
Kelarev, A. V.; Quinn, S. J.
\textit{Directed graphs and combinatorial properties of semigroups}.
Journal of Algebra, 251 (2002), 16--26.

\bibitem{Quinn2004}
Quinn, S. J.
\textit{A combinatorial property and divisibility graphs of monomial matrix semigroups}.
Semigroup Forum, 69 (2004), 209--218.

\bibitem{Hao2010}
Hao, Y.; Luo, Y.
\textit{Directed graphs and combinatorial properties of completely regular semigroups}.
Semigroup Forum, 81 (2010), 524--530.

\bibitem{ImrichWatkins1976}
Imrich, W.; Watkins, M. E.
\textit{On automorphism groups of Cayley graphs}.
Periodica Mathematica Hungarica, 7 (1976), 243--258.

\bibitem{Godsil1981}
Godsil, C. D.
\textit{On the full automorphism group of a graph}.
Combinatorica, 1 (1981), 243--256.

\bibitem{DoostabadiErfanianJafarzadeh2015}
Doostabadi, A.; Erfanian, A.; Jafarzadeh, A.
\textit{Some results on the power graphs of finite groups}.
ScienceAsia, 41 (2015), 73--78.

\bibitem{FengMaWang2016}
Feng, M.; Ma, X.; Wang, K.
\textit{The full automorphism group of the power (di)graph of a finite group}.
European Journal of Combinatorics, 52 (2016), 197--206.

\bibitem{HamzehAshrafi2017}
Hamzeh, A.; Ashrafi, A. R.
\textit{Automorphism groups of supergraphs of the power graph of a finite group}.
European Journal of Combinatorics, 60 (2017), 82--88.

\bibitem{AnithaRajkumar2025}
Anitha, T.; Rajkumar, R.
\textit{Automorphism group of the reduced power (di)graph of a finite group}.
Communications in Algebra, 53 (2025), 687--703.

\bibitem{YangChengZengShao2025}
Yang, B.; Cheng, Y.; Zeng, L.; Shao, Y.
\textit{Power graphs of Brandt semigroups}.
AKCE International Journal of Graphs and Combinatorics, 22 (2025), 350--353.

\bibitem{DolzanVerret2024}
Dol\v{z}an, D.; Verret, G.
\textit{The automorphism group of the zero-divisor digraph of matrices over an antiring}.
Ars Mathematica Contemporanea, 24 (2024), 317--325.

\bibitem{HuangYang2026}
Huang, J.-J.; Yang, J.-F.
\textit{On the automorphism groups of inner-automorphic Cayley graphs on alternating and symmetric groups}.
Discrete Mathematics, 349 (2026), 115063.

\bibitem{BrydenRowley2026}
Bryden, J.; Rowley, P.
\textit{Automorphism groups of the $\mathrm{PSL}_2(q)$ commuting involution graphs}.
Journal of Group Theory, 29 (2026), 545--559.

\bibitem{ChengShaoMa2025}
Cheng, Y.; Shao, Y.; Ma, X.
\textit{Green's graphs of a semigroup}.
Open Mathematics, 23 (2025), 20250187.

\bibitem{YangShaoZeng2026}
Yang, X.; Shao, Y.; Zeng, L.
\textit{Divisibility graphs of semigroups as weighted poset blow-ups}.
arXiv:2611.13455 (2026).

\bibitem{Howie1995}
Howie, J. M.
\textit{Fundamentals of Semigroup Theory}.
London Math. Soc. Monogr. (N.S.), vol. 12,
Oxford: Clarendon Press; New York: Oxford University Press, (1995).

\bibitem{Bondy2008}
Bondy, J. A.; Murty, U. S. R.
\textit{Graph Theory}.
Grad. Texts in Math., vol. 244,
New York: Springer, (2008).

\bibitem{DaveyPriestley2002}
Davey, B. A.; Priestley, H. A.
\textit{Introduction to Lattices and Order}.
2nd ed., Cambridge: Cambridge University Press, (2002).

\bibitem{Oman}
Oman, G.
\textit{A note on strongly J\'onsson binary relational structures}.
Algebra Universalis, 73 (2015), 97--101.







\end{thebibliography}
\end{document}